\documentclass[12pt]{article}

\usepackage[margin=2cm]{geometry} 
\usepackage[utf8]{inputenc}
\usepackage[english]{babel}
\usepackage{csquotes}
\usepackage[parfill]{parskip}
\usepackage{amssymb,amsmath,amsthm}
\usepackage{url}
\usepackage[yyyymmdd,hhmmss]{datetime}
\usepackage[bottom]{footmisc}
\usepackage{hyperref}
\usepackage{color} 
\usepackage[style=numeric,backref=true,backrefstyle=none,abbreviate=false,urldate=iso,seconds=true]{biblatex} 
\usepackage{titling}
\newcommand{\eqn}[1]{\begin{displaymath} #1 \end{displaymath}}
\newcommand{\neqn}[1]{\begin{equation} #1 \end{equation}}
\newcommand{\floor}[1]{{\left\lfloor #1 \right\rfloor}}
\newcommand{\ceiling}[1]{{\left\lceil #1 \right\rceil}}
\newcommand{\abs}[1]{\left\vert #1 \right\vert}
\newcommand{\set}[1]{{\left\{#1\right\}}}
\newcommand{\seqnum}[1]{\href{https://oeis.org/#1}{\rm \underline{#1}}}
\newcommand{\quadtext}[1]{\quad \text{#1} \quad}

\allowdisplaybreaks[4]

\newcommand{\currentdate}{\the\year--\twodigit{\the\month}--\twodigit{\the\day}}

\title{Factoring the Dirichlet series of $q$-powerful numbers}
\author{Lucas A. Brown}
\date{\currentdate}

\usepackage{fancyhdr}
\usepackage{lastpage}
\makeatletter
\renewenvironment{proof}[1][\proofname]{\par
  \vspace{-\topsep}
  \pushQED{\qed}%
  \normalfont
  \topsep0pt \partopsep0pt 
  \trivlist
  \item[\hskip\labelsep
        \itshape
    #1\@addpunct{.}]\ignorespaces
}{%
  \popQED\endtrivlist\@endpefalse
  \addvspace{0pt} 
}
\makeatother
\usepackage{thmtools}
\declaretheorem[style=plain]{theorem}
\declaretheorem[sibling=theorem,style=plain]{corollary}
\declaretheorem[sibling=theorem,style=plain]{lemma}
\declaretheorem[sibling=theorem,style=definition,qed=$\bullet$]{definition}

\hypersetup{
    pdftitle={Factoring the Dirichlet series of q-powerful numbers},
    pdfauthor={Lucas A. Brown},
    pdfsubject={math, mathematics},
    pdfkeywords={math, mathematics},
    colorlinks=true,
    linkcolor=blue,
    urlcolor=blue,
    citecolor=blue,
}

\newcommand{\QQ}[0]{\mathbb{Q}}
\newcommand{\ZZ}[0]{\mathbb{Z}}
\newcommand{\PP}[0]{\mathbb{P}}

\newcommand{\supth}[0]{\textsuperscript{th}}

\usepackage{tikz}
\usetikzlibrary{decorations.markings}
\usetikzlibrary{math}
\usepackage{ifthen}

\newcount\LemIter
\newcommand{\LemBisect}[3]{%
  \edef\LemLo{\fpeval{#1}}%
  \edef\LemHi{\fpeval{#2}}%
  \LemIter=0\relax
  \loop
    \edef\LemR{\fpeval{(\LemLo+\LemHi)/2}}%
    \ifnum\fpeval{(#3)<0}=1\relax
      \let\LemLo\LemR
    \else
      \let\LemHi\LemR
    \fi
    \advance\LemIter by 1\relax
  \ifnum\LemIter<12
  \repeat
  \edef\LemR{\fpeval{(\LemLo+\LemHi)/2}}%
}

\newcommand{\LemX}[1]{((#1)^2+1-(#1)^(2-2*\LemQ))/2}
\newcommand{\LemY}[1]{sqrt(max(0,(#1)^2-(\LemX{#1})^2))}

\newcommand{\LemPhase}[1]{%
  (\LemQ-1)*acosd(max(-1,min(1,(\LemX{#1})/(#1))))
  +acosd(max(-1,min(1,(\LemX{#1}-1)*(#1)^(\LemQ-1))))
}

\newcommand{\DrawLemniscate}[3]{%
  \begingroup
  \def\LemQ{#1}%
  \LemBisect{0.5}{1}{(#1-1)*ln(\LemR)+ln(1+\LemR)}
  \let\LemMin\LemR
  \LemBisect{1}{2}{(#1-1)*ln(\LemR)+ln(\LemR-1)}
  \let\LemMax\LemR
  \def\LemRad##1{((\LemMax+\LemMin)+(\LemMax-\LemMin)*cosd(##1))/2}
  \draw[blue,thick]
    plot[domain=0:360,samples=#3,variable=\t]
    ({\fpeval{\LemX{\LemRad{\t}}}},
     {\fpeval{sign(sind(\t))*\LemY{\LemRad{\t}}}})
    -- cycle;
  \foreach \k in {1,...,\fpeval{floor(#1/2)}} {%
    \LemBisect{\LemMin}{\LemMax}{180*(2*\k-1)-(\LemPhase{\LemR})}
    \edef\LemA{\fpeval{\LemX{\LemR}}}
    \edef\LemB{\fpeval{\LemY{\LemR}}}
    \fill[red] (\LemA,\LemB) circle[radius=#2];
    \fill[red] (\LemA,-\LemB) circle[radius=#2];
  }
  \ifodd#1\relax
    \fill[red] (-\LemMin,0) circle[radius=#2];
  \fi
  \endgroup
}

\begin{document}

\maketitle

\begin{abstract}
The \emph{$q$-powerful numbers} are those positive integers $n$ such that $p|n$ implies $p^q|n$ for all primes $p$.  Let $F_q$ be their Dirichlet generating function.  As special cases, we have $F_1(s) = \zeta(s)$ and $F_2(s) = \zeta(2s) \cdot \zeta(3s) / \zeta(6s)$.  Similar products can be written for larger $q$, though with infinitely many terms.  This paper analyzes the integer sequences that make up the exponents of those products.
\end{abstract}

\section{Introduction} \label{sec:Intro}

The \emph{$q$-powerful numbers} are those positive integers $n$ such that $p|n$ implies $p^q|n$ for all primes $p$.  Let $F_q$ be the set's Dirichlet generating function.  Then we have the Euler product
\eqn{F_q(s) = \prod_{p\in\PP} \left( 1 + \sum_{j=q}^\infty p^{-js} \right).}
It is known that $F_1(s) = \zeta(s)$ and
\eqn{F_2(s)=\zeta(2s)\cdot\zeta(3s)\cdot\zeta(6s)^{-1};}
in fact, deriving this is a common introductory exercise in the theory of Dirichlet series.  For $q>2$, a similar product can be derived, but with an infinite number of terms:
\neqn{F_q(s) = \prod_{k=1}^\infty \zeta(ks)^{a_k}. \label{eq:Fqfac}}
Expressions approaching this formula have appeared previously in the literature; for example, Bateman and Grosswald \cite{batemangrosswald1958} find
\eqn{F_q(s) = \zeta(qs) \cdot \zeta((q+1)s) \cdots \zeta((2q-1)s) \cdot \zeta((2q+2)s)^{-1} \cdot G(s),}
where $G(s)$ is an unspecified Dirichlet series whose abscissa of absolute convergence is at most $1/(2q+3)$, and Balasubramanian, Ramachandra, and Subbarao \cite[Prop.\ 1]{balaramasubba1988} and Martin and Yip \cite[Ex.\ 2.12]{martinyip2025} compute some more terms.  However, a formula for all the exponents $a_k$ appears to be missing from the literature; the goal of this article is to fill that gap, and to analyze the behavior of that sequence.

\subsection{Outline}

Let
\eqn{T_n = 1 \text{ for } 1 \leq n \leq q-1 \quadtext{and} T_q = 1-q \quadtext{and} T_n = T_{n-1} - T_{n-q} \text{ for } n > q.}
This is a constant-recursive sequence whose characteristic polynomial is $z^q - z^{q-1} + 1$.  Let $r_1$ be the largest magnitude of its roots, and let $\theta_1$ be the argument of the largest-magnitude root in the upper half-plane.

In \S\ref{sec:Formulas}, we prove that
\eqn{a_n = \frac{1}{n} \sum_{jk=n} \mu(k) (1 - T_j).}
In \S\ref{sec:Roots}, we examine the roots of the characteristic polynomial, culiminating in a proof that $\theta_1/(2\pi)$ is irrational and a proof that $\cos(n\theta_1)$ does not get exponentially close to $0$.

In \S\ref{sec:Growth}, we use the irrationality result to show that the set of accumulation points of $n \cdot a_n / r_1^n$ is $[-2,2]$, and we use the bound on $\cos(n\theta_1)$ to show that
\eqn{\lim_{n \rightarrow \infty} \abs{a_n}^{1/n} = r_1.}

\subsection{Notation}

$q$ is an integer $\geq 3$.

$F_q$ is the Dirichlet series of the $q$-powerful numbers.

$\zeta$ denotes the Riemann zeta function (in \S\S\ref{sec:Intro},\ref{sec:Formulas}) and roots of unity (elsewhere).

$\zeta_n$ denotes the principal $n$\supth\ root of unity.

$a_k$ is defined by \eqref{eq:Fqfac}.

$T_n$ is defined by \eqref{eq:Tdef}.

$p(z) = z^q - z^{q-1} + 1$.

We call $p$ the \emph{characteristic polynomial}, and we call its roots the \emph{characteristic roots}.

We use $r_j$ and $\theta_j$, where $1 \leq j \leq \floor{q/2}$, to denote the magnitudes and arguments of the characteristic roots in the upper half-plane.  The roots are sorted by magnitude in descending order: $r_1 > r_2 > \cdots$.  We use $r_0$ to denote the real characteristic root's magnitude when it exists, and set $r_0=0$ otherwise.

$\rho_j = r_j e^{i \theta_j}$.

The number $\rho_1$ is called the \emph{primary root}.

\emph{The egg} is the curve given in polar form by $r^2 - 2r \cos(\theta) + 1 = r^{2-2q}$.  (See Figure \ref{fig:egg}.)

$\mu_n^\times$ denotes the set of primitive $n$\supth\ roots of unity.

In Lemma \ref{lem:CharRootsRationalArgs}:
\begin{itemize}
\item $z = r e^{i \pi c}$ is a characteristic root, with $r > 0$ and $0 < c < 1$ and $c \in \QQ$.
\item $u = \overline{z} / z$.
\item $n$ is the integer such that $u \in \mu_n^\times$.
\item $f(x) = (x^{q-1} - 1) / (x^q - 1)$.
\item $e_j$ is the elementary symmetric polynomial of degree $j$ in $\mu_n^\times$.
\item $N = \prod_{\zeta \in \mu_n^\times} (\zeta \cdot f(\zeta)^2 - 1)$.
\item $A$ and $B$ are polynomials with integer coefficients.
\end{itemize}

\section{A formula for \texorpdfstring{$a_n$}{an}} \label{sec:Formulas}

\begin{theorem} \label{thm:PowerfulDirichletExps}
The Dirichlet generating function $F_q$ of the $q$-powerful numbers factors formally as
\eqn{F_q(s) = \prod_{k=1}^\infty \zeta(ks)^{a_k},}
where
\eqn{a_n = \frac{1}{n} \sum_{jk=n} \mu(k) (1 - T_j),}
\eqn{T_n = 1 \text{ for } 1 \leq n \leq q-1 \quadtext{and} T_q = 1-q \quadtext{and} T_n = T_{n-1} - T_{n-q} \text{ for } n > q,}
and the $a$-values are all integers.
\end{theorem}
\begin{proof}
We begin by rewriting the Euler product:
\begin{align*}
F_q(s) &= \prod_{p\in\PP} \left( 1 + \sum_{j=q}^\infty p^{-js} \right) \\
 &= \prod_{p\in\PP} \left( \frac{1 - p^{-s} + p^{-qs}}{1 - p^{-s}} \right).
\end{align*}
To write this as a product of zeta functions, we seek numbers $(a_k)_{k=1}^\infty$ such that
\neqn{\frac{1-x+x^q}{1-x} = \prod_{k=1}^\infty (1-x^k)^{-a_k}. \label{eq:Adef}}
(For now, we consider this only as an identity in the ring of formal power series; convergence considerations will wait until we have bounded $a_k$.)  We will then have
\begin{align*}
F_q(s) &= \prod_{p\in\PP} \prod_{k=1}^\infty (1-p^{-ks})^{-a_k} \\
 &= \prod_{k=1}^\infty \prod_{p\in\PP} (1-p^{-ks})^{-a_k} \\
 &= \prod_{k=1}^\infty \zeta(ks)^{a_k}.
\end{align*}
Returning now to \eqref{eq:Adef}, we see that the $a$-sequence is the inverse Euler transform of an integer sequence, and is therefore itself an integer sequence.  To compute it, we start by taking a logarithm:
\begin{align}
\log\left( \frac{1-x+x^q}{1-x} \right) &= \sum_{k=1}^\infty -a_k \log(1-x^k) \notag\\
 &= \sum_{k=1}^\infty a_k \sum_{j=1}^\infty \frac{x^{jk}}{j} \notag\\
 &= \sum_{k=1}^\infty \sum_{j=1}^\infty \frac{a_k}{j} x^{jk} \notag\\
 &= \sum_{n=1}^\infty x^n \sum_{jk=n} \frac{a_k}{j} \notag\\
 &= \sum_{n=1}^\infty \frac{x^n}{n} \sum_{jk=n} k a_k. \label{eq:logline}
\end{align}
Now define $T_n$ by
\neqn{-\log(1-x+x^q) = \sum_{n=1}^\infty \frac{T_n}{n} x^n. \label{eq:Tdef}}
Then \eqref{eq:logline} becomes
\eqn{\left( \sum_{n=1}^\infty \frac{x^n}{n} \right) - \sum_{n=1}^\infty \frac{T_n}{n} x^n = \sum_{n=1}^\infty \frac{x^n}{n} \sum_{jk=n} k a_k.}
Comparing coefficients gives
\eqn{1 - T_n = \sum_{jk=n} k a_k,}
and M\"{o}bius inversion yields
\eqn{a_n = \frac{1}{n} \sum_{jk=n} \mu(k) (1-T_j).}
It remains to determine $T_n$.  Differentiating \eqref{eq:Tdef} yields
\eqn{\sum_{n=1}^\infty T_n x^{n-1} = \frac{1-qx^{q-1}}{1-x+x^q}.}
We clear the denominator and invoke the distributive law to obtain
\eqn{\sum_{n=1}^\infty T_n x^{n-1} + \sum_{n=1}^\infty -T_n x^n + \sum_{n=1}^\infty T_n x^{n+q-1} = 1 - q x^{q-1},}
and reindexing yields
\eqn{\sum_{n=0}^\infty T_{n+1} x^n + \sum_{n=1}^\infty -T_n x^n + \sum_{n=q}^\infty T_{n+1-q} x^n = 1 - q x^{q-1}.}
Separating the $x^0$ term, the $x^1$ through $x^{q-1}$ terms, and the higher-degree terms yields
\eqn{T_1 + \sum_{n=1}^{q-1} (T_{n+1} - T_n) x^n + \sum_{n=q}^\infty (T_{n+1} - T_n + T_{n+1-q}) x^n = 1 - q x^{q-1}.}
Comparing coefficients then yields
\eqn{T_n = 1 \text{ for } 1 \leq n \leq q-1 \quadtext{and} T_q = 1-q \quadtext{and} T_{n+1} = T_n - T_{n+1-q} \text{ for } n \geq q,}
as desired.
\end{proof}

For $q=3,4,5,6$, the $a$-sequences are recorded in the OEIS \cite{oeis} as \seqnum{A401758}, \seqnum{A401767}, \seqnum{A401768}, and \seqnum{A401770}.

\section{Properties of the characteristic roots} \label{sec:Roots}

The sequence $(T_n)_{n=1}^\infty$ is a constant-recursive sequence whose characteristic polynomial is $z^q - z^{q-1} + 1$.  We therefore define:

\begin{definition}[Characteristic polynomial, characteristic roots, $p$]
We call $p(z) := z^q - z^{q-1} + 1$ the \emph{characteristic polynomial}, and its roots are called the \emph{characteristic roots}.
\end{definition}

\begin{definition}[Primary root, $\rho_j$, $r_j$, $\theta_j$]
The characteristic roots in the upper half-plane are denoted by $\rho_j = r_j e^{i \theta_j}$ for $1 \leq j \leq \floor{q/2}$, $r_j > 0$, and $0 < \theta_j < \pi$.  The index $j$ is assigned to the root with the $j$\supth-greatest magnitude.  When $q$ is odd, $r_0$ denotes the magnitude of the real root, and for even $q$, we take $r_0=0$.  The \emph{primary root} is $\rho_1$.
\end{definition}

It will turn out that, of the upper half-plane roots, root $j$ will have the $j$\supth-greatest real part and $j$\supth-smallest argument.  See Figure \ref{fig:egg} for an example.  Data on these roots for small $q$ is collected in Table \ref{tab:roots}.

\begin{lemma} \label{lem:CharRootsReal}
When $q$ is even, $p$ has no real roots.  When $q$ is odd, it has one real root, which is found between $-1$ and $0$.
\end{lemma}
\begin{proof}
On the negative reals, Descartes's rule of signs eliminates the possibility of roots when $q$ is even and establishes the existence of exactly one root when $q$ is odd.  Evaluating $p(-1)$ and $p(0)$ then confines that root to the interval $(-1,0)$.

The negative term is outweighed by the constant term on $[0,1]$ and by the leading term on $[1,\infty)$.
\end{proof}

\begin{lemma} \label{lem:CharRootsSimpleSymmetric}
All characteristic roots are simple and symmetrically placed about the real axis.
\end{lemma}
\begin{proof}
The roots of $p'$ are $0$ and $1-1/q$; evaluating $p$ at these points yields positive values.  Therefore $p$ and $p'$ have no roots in common, so all characteristic roots are simple.  The symmetry follows from the fact that the coefficients of $p$ are real.
\end{proof}

\begin{lemma} \label{lem:CharRootsSqrt3}
For $j > 0$, we have $\sqrt[4]{3} \geq r_j \geq 1/\sqrt[4]{3}$, and for odd $q$, we have $r_0 \geq 1/\sqrt{3}$.
\end{lemma}
\begin{proof}
Landau's inequality \cite[Eqs.\ 5,14]{landau1905} asserts that the Mahler measure of a monic polynomial is bounded above by the square root of the sum of the squares of its coefficients.  The Mahler measure, in turn, is the product of the magnitudes of the roots outside the unit circle.  This and Lemma \ref{lem:CharRootsSimpleSymmetric} give the upper bound.  The lower bounds come from applying similar considerations to the reciprocal polynomial.
\end{proof}

\begin{lemma} \label{lem:CharRootsIncreasingMags}
The magnitudes of the characteristic roots increase with their real parts and, in the upper half-plane, decrease with their arguments.
\end{lemma}
\begin{proof}
The equation $p(z) = 0$ can be rewritten as $1 - z = z^{1-q}$.  Taking magnitudes and setting $z = r e^{i\theta}$, we find
\neqn{r^2 - 2 r \cos(\theta) + 1 = r^{2-2q}. \label{eq:rthetacurve}}
This curve shall henceforth be called \emph{the egg}, for reasons evoked by Figure \ref{fig:egg}.

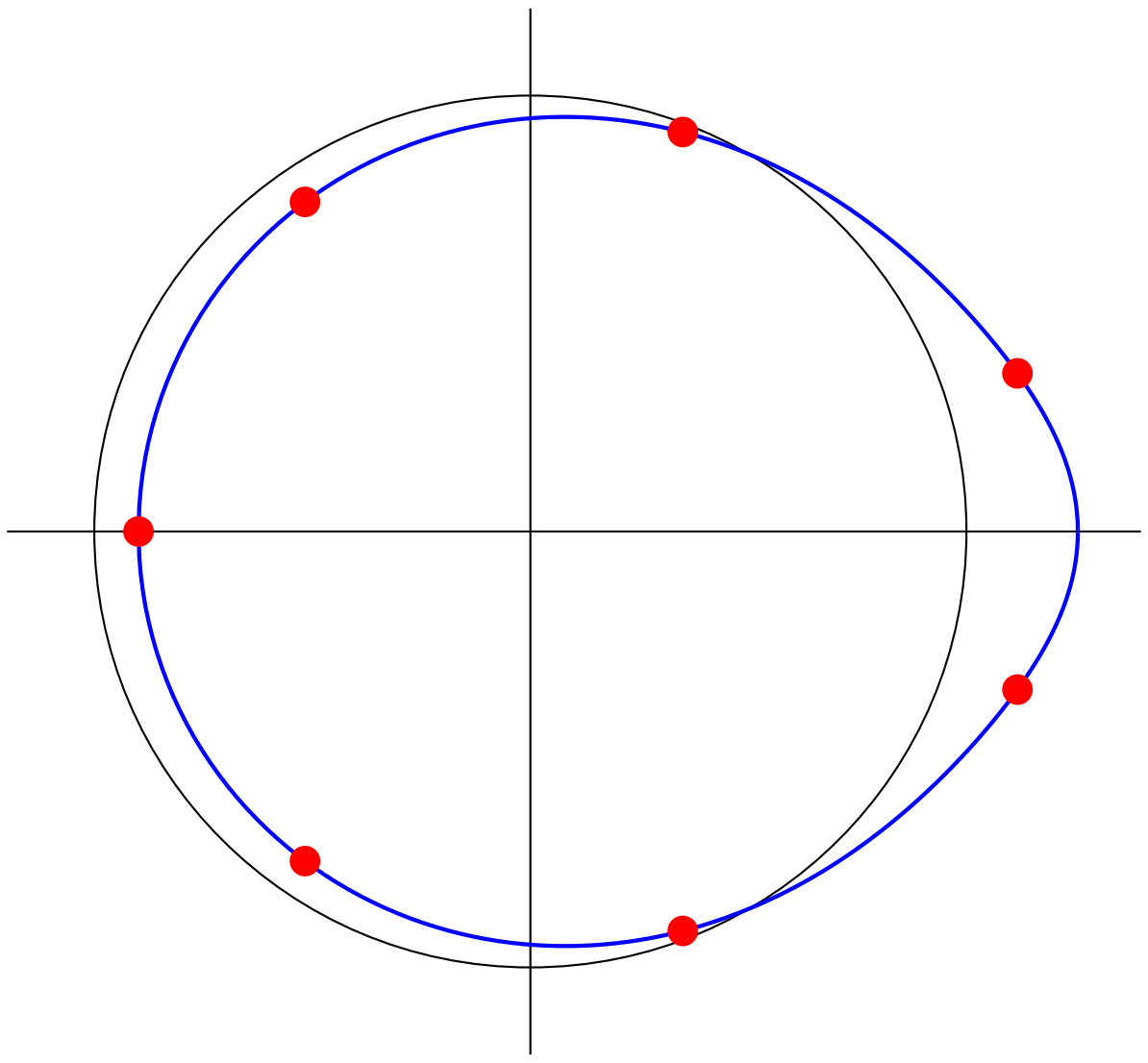
\begin{figure}[h!]
\centering
\begin{tikzpicture}[scale=3]
  \draw[] (-1.2,0) -- (1.4,0);
  \draw[] (0,-1.2) -- (0,1.2);
  \draw[] (0,0) circle[radius=1];
  \DrawLemniscate{7}{1.0pt}{361}
\end{tikzpicture}
\caption{The unit circle, the egg, and the characteristic roots, in the case $q=7$.} \label{fig:egg}
\end{figure}

Setting $x = \Re(z) = r \cos(\theta)$, \eqref{eq:rthetacurve} yields
\eqn{x = \frac{1}{2} \left( r^2 + 1 - r^{2-2q} \right)}
and subsequently
\eqn{\frac{dx}{dr} = r + (q-1) r^{1-2q} > 0.}
Meanwhile, differentiating w.r.t. $\theta$, we find
\eqn{2rr' + 2 r \sin(\theta) - 2 r' \cos(\theta) = (2-2q) r^{1-2q} r'}
and subsequently
\eqn{\frac{dr}{d\theta} = \frac{r \sin(\theta)}{\cos(\theta) - r + (1-q) r^{1-2q}}.}
Substituting from \eqref{eq:rthetacurve} to eliminate the cosine yields
\eqn{\frac{dr}{d\theta} = \frac{-2r^{2q} \sin(\theta)}{r^{2q} - r^{2q-2} + 2q - 1}.}
We have $r^{2q} - r^{2q-2} > -1$, so the denominator is always positive.  The numerator, meanwhile, is negative for $0 < \theta < \pi$, and the result follows.
\end{proof}

\begin{lemma} \label{lem:CharRoots1/2}
There are characteristic roots with real part $1/2$ if and only if $q \equiv 2 \pmod{6}$.
\end{lemma}
\begin{proof}
Setting $r=1$ in \eqref{eq:rthetacurve} yields $\cos(\theta)=1/2$.  Therefore the egg crosses the unit circle at $\zeta_6$ and $\zeta_6^5$.  The monotonicity of $r(\theta)$ established in the proof of Lemma \ref{lem:CharRootsIncreasingMags} then shows that these are the only points where the egg has this particular real part.

It remains to determine which values of $q$ put roots at $\zeta_6$ and $\zeta_6^5$.  To that end, we invoke the remainder theorem and have one case per residue class.  Evaluating $p(\zeta_6)$ and $p(\zeta_6^5)$ yields $0$ exactly when $q \equiv 2 \pmod{6}$.
\end{proof}

\begin{lemma} \label{lem:CharRootsVsCircle}
The characteristic roots with real part $>$, $=$, or $<1/2$ have magnitude $>$, $=$, or $<1$, respectively.
\end{lemma}
\begin{proof}
This follows from Lemma \ref{lem:CharRootsIncreasingMags} and the fact that the egg crosses the unit circle at $\zeta_6$ and $\zeta_6^5$.
\end{proof}

\begin{lemma} \label{lem:PrimaryRootAngle}
$r_1 > 1$ and $\theta_1 < \pi/3$.
\end{lemma}
\begin{proof}
By Lemmas \ref{lem:CharRootsSimpleSymmetric} and \ref{lem:CharRootsVsCircle}, the characteristic roots cannot all be on the unit circle.  By Vieta's formulas, the product of the roots' magnitudes is $1$.  Therefore, there is at least one root with magnitude $> 1$.  Rewriting $p(z) = 0$ gives us $1 - z = z^{1-q}$ and therefore
\eqn{\abs{1-z} = \abs{z}^{1-q}.}
For roots outside the unit circle, we have $\abs{z} > 1$, so this becomes
\eqn{\abs{1-z} < 1.}
The arguments of all points in this disk and outside the unit circle lie strictly between $\pm \pi/3$.
\end{proof}

\begin{lemma} \label{lem:CharRootsRationalArgs}
Every characteristic root $z$ such that $\arg(z)/\pi$ is rational is either real or a primitive sixth root of unity.
\end{lemma}
\begin{proof}
The real case is trivial.  For the non-real case, the polynomial's conjugate symmetry implies that it suffices to show that the only desired root in the upper half-plane is $\zeta_6$.  To that end, let $z = r e^{i \pi c}$ be a characteristic root, where $r > 0$ and $0 < c < 1$, with $c \in \QQ$.  Let $u = \overline{z}/z$.  Since $c \in \QQ$, there is an integer $n \geq 2$ such that $u \in \mu_n^\times$.  In fact, we have $n \geq 3$: if instead we had $n = 2$, then we would have $z = ir$, but $\Im(p(ir)) \neq 0$.

Both $z$ and $uz=\overline{z}$ are roots of $p$, so $p(z) - p(uz) = 0$, or
\neqn{(1 - u^q) z^q - (1 - u^{q-1}) z^{q-1} = 0. \label{eq:uz}}
Solving for $z$ yields
\eqn{z = \frac{u^{q-1} - 1}{u^q - 1}.}
This denominator does not vanish: if it did, then \eqref{eq:uz} would imply $u^{q-1} - 1$ also vanished, so we would have $u=1$, so $z$ would be real.

Define
\eqn{f(x) = \frac{x^{q-1} - 1}{x^q - 1}.}
Then $p(f(u)) = 0$.  After clearing denominators, this yields a polynomial equation with integer coefficients satisfied by a primitive $n$\supth\ root of unity; therefore,
\eqn{p(f(\zeta)) = 0 \qquad \text{for all } \zeta \in \mu_n^\times.}
For every such $\zeta$, we have $\overline{f(\zeta)} = \zeta \cdot f(\zeta)$, so
\neqn{\abs{f(\zeta)}^2 - 1 = \zeta \cdot f(\zeta)^2 - 1. \label{eq:zfz}}
Now consider the number
\eqn{N = \prod_{\zeta \in \mu_n^\times} \left( \zeta \cdot f(\zeta)^2 - 1 \right).}
This is a symmetric rational function with integer coefficients, evaluated on $\mu_n^\times$.  By the fundamental theorem of symmetric polynomials, there exist polynomials $A$ and $B$ with integer coefficients such that
\eqn{N = \frac{A(e_1,e_2,\ldots,e_{\phi(n)})}{B(e_1,e_2,\ldots,e_{\phi(n)})},}
where $e_j$ is the elementary symmetric polynomial of degree $j$ in the elements of $\mu_n^\times$.  By definition and Vieta's formulas,
\eqn{\Phi_n(x) = \prod_{\zeta \in \mu_n^\times} (x - \zeta) = \sum_{j=0}^{\phi(n)} (-1)^j e_j x^{\phi(n)-j}.}
Therefore $e_j \in \ZZ$ for each $j$, so $N \in \QQ$.  $N$ is also an algebraic integer, since each $\zeta$ and $f(\zeta)$ is a root of a monic integer polynomial.  Therefore $N \in \ZZ$.  Furthermore, since $p(f(\zeta)) = 0$ for each $\zeta$, Lemma \ref{lem:CharRootsSqrt3} tells us
\eqn{-1 < \abs{f(\zeta)}^2 - 1 \leq \sqrt{3} - 1 < 1.}
Therefore, by \eqref{eq:zfz}, each term in the product defining $N$ has magnitude $<1$, so in fact $N=0$.  Therefore, for at least one $\zeta$, we have
\eqn{\zeta \cdot f(\zeta)^2 - 1 = 0.}
Substituting in the definition of $f$ and clearing denominators gives us an integer polynomial with $\zeta \in \mu_n^\times$ as a root, so in fact this equation holds for all $\zeta \in \mu_n^\times$.  In particular, it holds at $\zeta = u$, giving us
\eqn{1 = \abs{u \cdot f(u)^2} = \abs{u \cdot z^2} = \abs{z}^2,}
and the result follows.
\end{proof}

\begin{lemma} \label{lem:Baker}
There exists a constant $C_q$ such that $\abs{\cos(n \theta_1)} > n^{-C_q}$ for all sufficiently large $n$.
\end{lemma}
\begin{proof}
Let $u = \rho_1 / \overline{\rho_1} = e^{2i\theta_1}$.  For each $n$, select an integer $m$ such that $\abs{2n\theta_1 - (2m-1)\pi} \leq \pi$, and define
\eqn{\Lambda_n = n \log(u) - (2m-1)\log(-1) = i \cdot (2n\theta_1 - (2m-1)\pi).}
We have $2\abs{\cos(t)} = \abs{e^{2it}+1}$ for all real $t$, and
\eqn{\abs{e^{it} - 1} = 2 \abs{\sin\left(\frac{t}{2}\right)} \geq \frac{2}{\pi} \abs{t}}
on the interval $-\pi \leq t \leq \pi$, so
\eqn{2\abs{\cos(n \theta_1)} = \abs{e^{2in\theta_1} + 1} = \abs{-e^{2in\theta_1-(2m-1)i\pi} + 1} = \abs{e^{\Lambda_n} - 1} = 2 \abs{\sin\left(\frac{\Lambda_n}{2i}\right)} \geq \frac{2}{\pi} \abs{\Lambda_n}.}
By Lemma \ref{lem:CharRootsRationalArgs}, $\Lambda_n \neq 0$.  Invoking Baker's theorem \cite{bakerwustholz1993} completes the proof.
\end{proof}

\section{Growth of \texorpdfstring{$a$}{a} and \texorpdfstring{$T$}{T}} \label{sec:Growth}

We now examine the growth of $(a_n)_{n=1}^\infty$.  In light of Theorem \ref{thm:PowerfulDirichletExps}, the first step is to examine $(T_n)_{n=1}^\infty$.
To that end, we obtain a general term for $T$.
\begin{lemma} \label{lem:Tpowersum}
For all $n \geq 1$, we have $\displaystyle T_n = \sum_{\rho:p(\rho)=0} \rho^n$.
\end{lemma}
\begin{proof}
From \eqref{eq:Tdef}, we have
\begin{align*}
\sum_{n=1}^\infty \frac{T_n}{n} x^n &= - \log( x^q \cdot p(1/x)) \\
 &= - \sum_{\rho:p(\rho)=0} \log(1 - \rho x).
\end{align*}
Invoking the logarithm's power series and comparing coefficients completes the proof.
\end{proof}

Now that we have a general term for $T$, we examine its extreme behavior.

\begin{theorem} \label{thm:Taccumulation}
The set of accumulation points of $T_n / r_1^n$ is $[-2,2]$.
\end{theorem}
\begin{proof}
In light of Lemma \ref{lem:CharRootsSimpleSymmetric}, we can rewrite Lemma \ref{lem:Tpowersum} as

\neqn{T_n = (-r_0)^n + 2 \sum_{j=1}^{\floor{q/2}} r_j^n \cos(n \theta_j). \label{eq:Tncos}}
Asymptotically in $n$, the $j=1$ term dominates all other terms.  More precisely, pulling the $j=1$ term out of the sum and dividing by $r_1^n$ yields
\neqn{\frac{T_n}{r_1^n} = \left(\frac{-r_0}{r_1}\right)^n + 2\cos(n\theta_1) + 2 \sum_{j=2}^{\floor{q/2}} \left(\frac{r_j}{r_1}\right)^n \cos(n \theta_j). \label{eq:Tnr1n}}
Every term on the right, except $2\cos(n\theta_1)$, decays to $0$ exponentially in $n$; invoking Lemma \ref{lem:CharRootsRationalArgs} and the Kronecker approximation theorem \cite[\S1]{kronecker1884} completes the proof.
\end{proof}

\begin{corollary} \label{cor:Aaccumulation}
The set of accumulation points of $n \cdot a_n / r_1^n$ is $[-2,2]$.
\end{corollary}
\begin{proof}
By pulling the $j=n$ term out of Theorem \ref{thm:PowerfulDirichletExps}'s formula for $a_n$, we have
\eqn{\frac{n \cdot a_n + T_n}{r_1^n} = \frac{1}{r_1^n} + \frac{1}{r_1^n} \cdot \sum_{\substack{jk = n \\ j \neq n}} \mu(k) (1 - T_j).}
The number of terms in the sum is subpolynomial in $n$, and by Theorem \ref{thm:Taccumulation}, each remaining term is $O(r_1^{n/2})$.  Therefore the RHS collapses to $0$ as $n$ gets large, and the result follows.
\end{proof}

\begin{corollary} \label{cor:Tnrootn}
$\displaystyle \lim_{n \rightarrow \infty} \abs{T_n}^{1/n} = r_1$.
\end{corollary}
\begin{proof}
In \eqref{eq:Tnr1n}, Lemma \ref{lem:Baker} establishes that the cosine term cannot get exponentially small in $n$; meanwhile, the remaining terms on the RHS approach $0$ exponentially.
\end{proof}

\begin{corollary} \label{cor:Anrootn}
$\displaystyle \lim_{n \rightarrow \infty} \abs{a_n}^{1/n} = r_1$.
\end{corollary}
\begin{proof}
By pulling the $j=n$ term out of Theorem \ref{thm:PowerfulDirichletExps}'s formula for $a_n$, we have
\eqn{n \cdot a_n = 1 - T_n + \sum_{\substack{jk = n \\ j \neq n}} \mu(k) (1-T_j).}
An application of \eqref{eq:Tnr1n} turns this into
\neqn{n \cdot a_n = -2 r_1^n \cos(n \theta_1) + O\left( R^n + n \cdot r_1^{n/2} \right), \label{eq:nancos}}
where $r_2 < R < r_1$ (or $r_0 < R < r_1$, in the case $q=3$).  Lemma \ref{lem:Baker} ensures that the cosine cannot become exponentially small in $n$, while the error term is exponentially smaller than the leading term, and the result follows.
\end{proof}

\begin{corollary}
$a_n \neq 0$ for all sufficiently large $n$.
\end{corollary}

\begin{corollary}
The positive and negative values of $a_n$ have natural densities of $1/2$.  For sufficiently large $n$, they come in blocks of lengths $\floor{\pi/\theta_1}$ and $\ceiling{\pi/\theta_1}$.
\end{corollary}
\begin{proof}
By \eqref{eq:nancos} and Lemma \ref{lem:Baker}, $a_n$ and $\cos(n\theta_1)$ have opposite signs for all sufficiently large $n$.  The result then follows by invoking Lemma \ref{lem:CharRootsRationalArgs} and Weyl's equidistribution theorem \cite[Satz 2]{weyl1916}.
\end{proof}

Now that we understand the growth of $(a_k)_{k=1}^\infty$, we can consider the convergence of \eqref{eq:Fqfac}.

\begin{theorem} \label{thm:Convergence}
The abscissae of convergence and absolute convergence of the product
\eqn{\prod_{k=q}^\infty \zeta(ks)^{a_k}}
are $\log_2(r_1)$.
\end{theorem}
Note that we have started this product at $k=q$.  Since $a_1 = \cdots = a_{q-1} = 0$, this allows us to ignore considerations about poles at $s = 1,\ldots,1/(q-1)$ without actually altering the value of the product anywhere else.
\begin{proof}
Let $x = \Re(s)$.  For $x > \log_2(r_1)$, as $k \rightarrow \infty$, we have $\log(\zeta(kx)) = 2^{-kx} + O(3^{-kx})$ and (by Corollary \ref{cor:Aaccumulation}) $\abs{a_k} < r_1^k$, so the sum
\eqn{\sum_{k=q}^\infty \abs{a_k} \cdot \abs{\log(\zeta(kx))}.}
is bounded, which implies the absolute convergence of the product.

Now suppose that $0 < x < \log_2(r_1)$.  Then by Corollary \ref{cor:Anrootn},
\eqn{\lim_{k \rightarrow \infty} \abs{a_k \cdot \log(\zeta(kx))}^{1/k} > 1,}
which implies the divergence of the product.
\end{proof}

\begin{corollary} \label{cor:equality}
The equality of formal series
\eqn{F_q(s) = \prod_{k=q}^\infty \zeta(ks)^{a_k}}
is also an equality of functions for $\Re(s) > \max\set{1/q, \log_2(r_1)}$.
\end{corollary}

\begin{table}[h!]
\centering
\begin{tabular}{|c||c|c|c|} \hline
$q$ & $r_1$ & $\theta_1$ & $2\pi/\theta_1$ \\\hline\hline
 3 & 1.1509639253 & 0.7038577213 & 8.9267832362 \\\hline
 4 & 1.1837518186 & 0.5340577160 & 11.7649930321 \\\hline
 5 & 1.1873801922 & 0.4318126265 & 14.5507215906 \\\hline
 6 & 1.1822453665 & 0.3632060120 & 17.2992326672 \\\hline
 7 & 1.1744646512 & 0.3138586802 & 20.0191541742 \\\hline
 8 & 1.1661535702 & 0.2765967455 & 22.7160493045 \\\hline
 9 & 1.1580869043 & 0.2474299479 & 25.3937947294 \\\hline
10 & 1.1505375147 & 0.2239576621 & 28.0552370793 \\\hline
11 & 1.1435781365 & 0.2046470312 & 30.7025480402 \\\hline
12 & 1.1372002805 & 0.1884723748 & 33.3374337362 \\\hline
13 & 1.1313639815 & 0.1747209141 & 35.9612662343 \\\hline
14 & 1.1260193103 & 0.1628815963 & 38.5751702450 \\\hline
15 & 1.1211156991 & 0.1525782592 & 41.1800825429 \\\hline
16 & 1.1166058066 & 0.1435277628 & 43.7767940047 \\\hline
17 & 1.1124468924 & 0.1355128326 & 46.3659801511 \\\hline
18 & 1.1086010598 & 0.1283639081 & 48.9482238455 \\\hline
19 & 1.1050350037 & 0.1219466917 & 51.5240324953 \\\hline
20 & 1.1017195691 & 0.1161534103 & 54.0938513129 \\\hline
21 & 1.0986292597 & 0.1108965571 & 56.6580736922 \\\hline
22 & 1.0957417640 & 0.1061043292 & 59.2170494388 \\\hline
23 & 1.0930375242 & 0.1017172462 & 61.7710913751 \\\hline
24 & 1.0904993567 & 0.0976856087 & 64.3204806990 \\\hline
25 & 1.0881121230 & 0.0939675617 & 66.8654713737 \\\hline
26 & 1.0858624486 & 0.0905276016 & 69.4062937568 \\\hline
27 & 1.0837384816 & 0.0873354119 & 71.9431576227 \\\hline
28 & 1.0817296888 & 0.0843649474 & 74.4762547016 \\\hline
29 & 1.0798266808 & 0.0815937047 & 77.0057608239 \\\hline
30 & 1.0780210637 & 0.0790021391 & 79.5318377450 \\\hline
\end{tabular}
\caption{Some data on the primary roots.} \label{tab:roots}
\end{table}

\section{AI usage disclosure}

ChatGPT was used to create the proof of Lemma \ref{lem:CharRootsRationalArgs} and the TikZ code that draws Figure \ref{fig:egg}.  It was also given prompts resembling ``examine this document for errors".  The author affirms that the proof is valid and that the figure is accurate.  The rest of this paper is artisanal math.

\section{Acknowledgements}

The author would like to thank the anonymous YouTuber behind the \emph{Zeta Explained} channel, whose 78\supth\ video \cite{zeta78} inspired this investigation.

\printbibliography

\end{document}